\documentclass{amsart}

\usepackage{amsmath,amssymb,amsthm}

\newtheorem{prop}{Proposition}
\newtheorem{thm}[prop]{Theorem}
\newtheorem{lem}[prop]{Lemma}
\newtheorem{cor}[prop]{Corollary}

\theoremstyle{definition}

\newtheorem*{ack}{Acknowledgements}
\newtheorem*{AI}{AI Declaration}

\newcommand{\co}{\colon\thinspace}

\newcommand{\calC}{\mathcal{C}}

\newcommand{\bbL}{\mathbb{L}}

\newcommand{\Z}{\mathbb{Z}}

\begin{document}

\author[H.~Geiges]{Hansj\"org Geiges}
\address{Mathematisches Institut, Universit\"at zu K\"oln,
Weyertal 86--90, 50931 K\"oln, Germany}
\email{geiges@math.uni-koeln.de}
\author[J.~Hedicke]{Jakob Hedicke}
\address{Institute for Advanced Study, 1 Einstein Drive,
Princeton, NJ 08540, USA}
\email{jakob.hedicke@gmail.com}
\author[M.~Sa\u{g}lam]{Murat Sa\u{g}lam}
\address{Mathematisches Institut, Universit\"at zu K\"oln,
Weyertal 86--90, 50931 K\"oln, Germany}
\email{msaglam@math.uni-koeln.de}

\title{Contact structures that force entropy}

\date{}

\begin{abstract}
A recent result of Cristofaro-Gardiner and Edtmair on the
existence of Birkhoff sections for Reeb flows in
dimension three implies that
contact structures on non-graph manifolds
force positive topological entropy.
We relate their result to our previous work on
Bott-integrable contact structures and extend it to graph
manifolds, subject to a homological condition on the
contact structure. We also establish this dichotomy:
An overtwisted contact structure
on a closed $3$-manifold is either Bott
integrable or it forces topological entropy.
\end{abstract}



\maketitle

%%%%%%%%%%%%%%%%%%%%%%%%%%%%%%%%%%%%%%%%%%%%%%%%%%%%%%%%%%%%%%%%%%%%%%

\section{Introduction}
For the last few decades, topological entropy of $3$-dimensional Reeb flows
has been a major topic in symplectic dynamics. A number of significant
results provide criteria for contact structures or transverse links to
force positive topological entropy of any adapted Reeb
flow \cite{masc11,alve16-pos,alve16-cyl,ach19,alpi22}. It is worth observing
that all the known criteria for contact structures to force entropy
imply tightness of the contact structure. This led Alves--Colin--Honda
to ask~\cite[Question~1.5]{ach19}: Does there exist an overtwisted contact
$3$-manifold on which every Reeb flow has positive topological entropy?

In order to gain a better understanding of zero entropy Reeb flows,
in \cite{ghs24} we initiated the study of Bott-integrable Reeb flows.
These are natural examples of zero-entropy flows thanks to a theorem
of Paternain~\cite{pate91} and, as shown in \cite{ghs24,ghs26},
have strong contact topological implications. In particular,
Bott-integrable contact structures exist precisely on graph manifolds.

Throughout, we consider closed, oriented $3$-manifolds
and coorientable contact structures inducing the given orientation.
Recall that a $3$-dimensional Reeb flow is \emph{Bott integrable} if it
admits an invariant Morse--Bott function. Our aim has been to
characterise Bott-integrable contact structures, i.e., the ones admitting
a Bott-integrable Reeb flow, in order to understand, from the contact
topological perspective, the potential gap between those two dynamical
behaviours: forcing vs.\ not forcing of positive entropy.
For instance, here is the main result of \cite{ghs26}.

\begin{thm}
\label{thm:ghs26}
An overtwisted contact structure on a closed $3$-manifold is
Bott integrable if and only if the Poincar\'e dual of its Euler class
can be represented by a graph link, i.e., a link whose exterior
is a graph manifold.\qed
\end{thm}

In the integrable case, the link representing the
Euler class can be realised as a link of Reeb orbits of
an integrable Reeb flow. In fact, the existence of a link
transverse to the contact structure and representing the
Euler class is a necessary condition for Bott integrability,
no matter whether the contact structure is overtwisted or tight.
In the tight case, however, it is not sufficient.
A typical example is the canonical contact structure on the unit cotangent
bundle of a hyperbolic surface; see~\cite{masc11}.
Here the Euler class, which is trivial, can be represented by a graph link,
but all Reeb flows have positive topological entropy and hence are not
integrable. For zero entropy Reeb flows associated with tight contact
structures, integrability is an open question, in general.

We also showed that on a Seifert manifold, every overtwisted
contact structure is Bott integrable. Thus, for Seifert fibred
manifolds the answer to \cite[Question~1.5]{ach19}
is negative. Moreover, as
explained in~\cite{ghs26}, the existence of zero entropy Reeb flows
that cannot be approximated by Bott integrable ones would go some
way towards answering a question of Katok~\cite[Problem~1]{kato09}.

Very recently Cristofaro-Gardiner and Edtmair~\cite{cge26}
proved the striking result that every Reeb flow on a closed $3$-manifold
has a Birkhoff section. They also noted the following
corollary~\cite[Corollary~5]{cge26}.

\begin{thm}[Cristofaro-Gardiner, Edtmair]
\label{thm:cge}
Let $M$ be a closed $3$-manifold, and let $\bbL\subset M$ be a
(possibly empty) link. Then there exists a zero entropy Reeb flow
on $M$ containing $\bbL$ in the set of periodic Reeb orbits if and
only if $\bbL$ is a graph link.\qed
\end{thm}

The easier `if' direction of this statement is based
essentially on our constructions in~\cite{ghs24}. For now, however,
we are more interested in the much deeper `only if' direction,
which relies on the existence of Birkhoff sections. An immediate
consequence (by taking $\bbL$ to be the empty link)
is that on a non-graph manifold, every contact structure forces
positive topological entropy. In particular,
Cristofaro-Gardiner and Edtmair provide
a positive answer to the question of Alves--Colin--Honda
for all non-graph manifolds.
\section{Entropy forcing}
The following theorem extends the entropy forcing result of
Cristofaro-Gardiner and Edtmair to graph manifolds; our proof
(which heavily relies on their result) does not make a distinction
between the ambient manifold being graph or not.

\begin{thm}
\label{thm:main}
Let $M$ be a closed $3$-manifold, and let $\xi$ be a
contact structure on $M$ whose Euler class cannot be represented by a
graph link. Then $\xi$ forces positive topological entropy. 
\end{thm}

Contrapositively, if $\xi$ does admit a zero-entropy Reeb flow,
its Euler class can be represented by a graph link, but no
claim is made about this link being realised by Reeb orbits.

In combination with Theorem~\ref{thm:ghs26}, we can formulate
Theorem~\ref{thm:main} for overtwisted contact
structures more succinctly as a dichotomy.

\begin{cor}
An overtwisted contact structure on a closed $3$-manifold
is either Bott-integrable or it forces positive
topological entropy.\qed
\end{cor}

By the discussion in \cite[Section~6]{ghs26}, examples of
overtwisted contact structures on a graph manifold that force entropy are
all overtwisted contact structures of nontrivial Euler class
on the mapping torus of Arnold's cat map.

The proof of Theorem~\ref{thm:main} relies on
Theorem~\ref{thm:cge}, the solution of the
Weinstein conjecture by Taubes~\cite{taub07}, and a
simple lemma about cables of graph links. We shall also
give a homological reformulation of the entropy forcing
condition, which makes the connection with our work in
\cite{ghs26} more transparent and provides a `computable'
criterion.
\section{Proof of Theorem~\ref{thm:main}}
Here is a general lemma about graph links, which we shall
use a couple of times.

\begin{lem}
Let $\bbL=K_1\sqcup\ldots\sqcup K_n\subset M$ be a graph link. For
each $i\in\{1,\ldots,n\}$, pick $m_i$ parallel copies $K_{ij}$
of~$K_i$, that is, pairwise disjoint isotopic copies of $K_i$ on
the boundary $\partial(\nu K_i)$ of a tubular neighbourhood
of~$K_i$. In particular, the $K_{ij}$ are pairwise isotopic
longitudes in the $2$-torus $\partial(\nu K_i)$.

Then $\bbL':=\bigsqcup_{i,j} K_{ij}$ is also a graph link.
\end{lem}

\begin{proof}
Think of the exterior of $\bbL$ as the complement of open tubular
neighbourhoods slightly larger than the $\nu K_i$ in the
statement of the lemma. Let $\Sigma_i$ be a closed $2$-disc $D_i$ with
$m_i$ open discs removed. Then the exterior of $\bbL'$ is obtained from the
exterior of $\bbL$ (which is a graph manifold by assumption)
by gluing the graph manifolds $\Sigma_i\times S^1$ along
$\partial D_i\times S^1$ to the boundary tori of the exterior
of~$\bbL$, sending $\{*\}\times S^1\subset\partial D_i\times S^1$
to the longitude class of the $K_{ij}$.
\end{proof}

Notice that if the link is oriented,
homologically we have $[\bbL]=\sum_i m_i[K_i]$
in $H_1(M)$.

We now turn to the proof of Theorem~\ref{thm:main}.
By assumption, the Poincar\'e dual $e(\xi)\in H_1(M)$
of the Euler class of $\xi$ cannot be represented by a graph link.
Since every closed $3$-manifold is spin, the Euler class of $\xi$ is even,
and we may choose a homology class $\Gamma\in H_1(M)$ such that
$2\Gamma+e(\xi)=0$. By the lemma, $\Gamma$ is not represented by a graph
link either, for any (oriented) link representing $\Gamma$ can be
`doubled' as in the lemma to a link representing,
after reversal of orientations, $-2\Gamma=e(\xi)$.

Now, given any contact form $\alpha$ defining $\xi$, the theorem of
Taubes \cite[Theo\-rem~1.1]{taub07}, giving a positive answer to the
Weinstein conjecture, says that there is a collection of Reeb
orbits $\gamma_1,...,\gamma_n$ and positive weights $m_1,...,m_n$ such
that $\sum m_i [\gamma_i]=\Gamma$. The link
$\bbL:=\bigsqcup\gamma_i$ is not graph, for otherwise---again
by the lemma---the class $\Gamma$ would have a representation by
a graph link.

By Theorem~\ref{thm:cge}, the Reeb flow of $\alpha$ has positive entropy.
This concludes the proof of Theorem~\ref{thm:main}.
\section{A homological reformulation}
We now want to use Yano's homological characterization~\cite{yano85} of graph
links in order to give a homological reformulation of the
entropy forcing criterion in Theorem~\ref{thm:main} for graph manifolds.
The work of Yano was instrumental in the proof of Theorem~\ref{thm:ghs26}.

We begin with the case that
$M$ is a graph manifold prime to $S^1\times S^2$. From the
JSJ decomposition of $M$ one obtains the associated JSJ complex $\calC_M$,
where each Seifert fibered piece corresponds to a vertex, and every
common boundary component of these pieces gives rise to an edge.
This construction also gives rise to a natural collapsing map 
$\rho^M\co M\rightarrow\calC_M$. 
Now the theorem of Yano says that a homology class $u\in H_1(M)$ is
represented by a graph link if and only if $\rho^M_*(u)=0$. 

Hence, this case of Theorem~\ref{thm:main} can be stated as follows.

\begin{prop}
If $\xi$ is a contact structure on a graph manifold
$M$ prime to $S^1\times S^2$, then
\[ \rho^M_*([e(\xi)])\neq 0\quad \Longrightarrow \quad h_{top}(\alpha)>0\]
for any contact form $\alpha$ defining $\xi$.\qed
\end{prop}

When $M$ is a graph manifold \emph{not} prime to $S^1\times S^2$,
one chooses a decomposition 
$M=N\#k(S^1\times S^2)$, with
$N$ a graph manifold prime to $S^1\times S^2$.
Write elements of $H_1(M)$ as pairs $(a,b)$ with respect to splitting
$H_1(M)=H_1(N)\oplus\Z^k$. For $b\neq 0$, define $m(b)$ as the largest natural
number dividing $b\in\Z^k$, and set $m(0)=0$. Yano shows that
$e=(a,b)\in H_1(M)$ is represented by a graph link
if and only if $\rho^N_*(a)$ is divisible by $m(b)$.

Again, this translates into a purely homological condition on the
Poincar\'e dual $e(\xi)$ of the Euler class (not to be
represented by a graph link) that forces all
Reeb flows associated with $\xi$ to have positive topological entropy.
\begin{ack}
We thank Marcelo Alves for many fruitful conversations about
entropy forcing. J.~H.\ gratefully
acknowledges support from the Institute for Advanced Study
and an anonymous donor.
M.~S.\ is supported by the Deutsche Forschungsgemeinschaft on the project
``Reeb flows with symmetries: dynamics and topology''
(SA 5534/1-1, Projektnummer 568330991).
\end{ack}

\begin{AI}
No AI.
\end{AI}

\end{document}